\documentclass[11pt]{amsart}
\usepackage[utf8]{inputenc}
\usepackage{amsmath,amssymb,mathtools}
\usepackage{mathrsfs}
\usepackage{aliascnt}
\usepackage{microtype}
\usepackage[a4paper,margin=25mm]{geometry}
\usepackage{xcolor}
\usepackage[
  colorlinks=true,
  linkcolor=blue,
  citecolor=blue,
  urlcolor=blue,
  filecolor=blue,
  linktoc=all,
  bookmarksopen=true,
  bookmarksnumbered=true,
  pdfpagemode=UseOutlines
]{hyperref}
\usepackage{bookmark}

\allowdisplaybreaks
\numberwithin{equation}{section}

\newaliascnt{proposition}{theorem}
\newtheorem{proposition}[proposition]{Proposition}
\aliascntresetthe{proposition}
\newaliascnt{lemma}{theorem}
\newtheorem{lemma}[lemma]{Lemma}
\aliascntresetthe{lemma}
\theoremstyle{remark}
\newaliascnt{remark}{theorem}
\newtheorem{remark}[remark]{Remark}
\aliascntresetthe{remark}
\newaliascnt{example}{theorem}

\aliascntresetthe{example}

\usepackage[noabbrev]{cleveref}

\crefname{theorem}{Theorem}{Theorems}
\Crefname{theorem}{Theorem}{Theorems}
\crefname{proposition}{Proposition}{Propositions}
\Crefname{proposition}{Proposition}{Propositions}
\crefname{lemma}{Lemma}{Lemmas}
\Crefname{lemma}{Lemma}{Lemmas}
\crefname{remark}{Remark}{Remarks}
\Crefname{remark}{Remark}{Remarks}
\crefname{example}{Example}{Examples}
\Crefname{example}{Example}{Examples}
\crefname{section}{Section}{Sections}
\Crefname{section}{Section}{Sections}
\crefname{subsection}{Section}{Sections}
\Crefname{subsection}{Section}{Sections}
\crefname{equation}{Equation}{Equations}
\Crefname{equation}{Equation}{Equations}

\hypersetup{
  pdftitle={The Musta\c{t}\u{a}--Olano--Popa m-Adic Approximation Conjecture for Hodge Ideals},
  pdfauthor={Shijie Zheng and Huaiqing Zuo}
}

\title[The Musta\c{t}\u{a}--Olano--Popa m-adic approximation conjecture for Hodge ideals]
{The Musta\c{t}\u{a}--Olano--Popa \texorpdfstring{$\mathfrak m$}{m}-Adic Approximation Conjecture for Hodge Ideals}
\author{Shijie Zheng}
\address{Department of Mathematical Sciences, Tsinghua University, Beijing 100084, P. R. China}
\email{zheng-sj23@mails.tsinghua.edu.cn}
\author{Huaiqing Zuo}
\address{Department of Mathematical Sciences, Tsinghua University, Beijing 100084, P. R. China}
\email{hqzuo@mail.tsinghua.edu.cn}

\theoremstyle{plain}
\newtheorem*{maintheorem}{Main Theorem}
\newtheoremstyle{citedstatement}
  {\topsep}{\topsep}{\itshape}{}{\bfseries}{.}{.5em}
  {\thmname{#1}\thmnumber{ #2}\thmnote{ {\normalfont#3}}}
\theoremstyle{citedstatement}
\newaliascnt{conjecture}{theorem}
\newtheorem{conjecture}[conjecture]{Conjecture}
\aliascntresetthe{conjecture}
\crefname{conjecture}{Conjecture}{Conjectures}
\Crefname{conjecture}{Conjecture}{Conjectures}
\newcommand{\mainthmref}{\hyperref[thm:approx]{Main Theorem}}

\begin{document}
\begin{abstract}
We prove the $\mathfrak m$-adic approximation conjecture of Musta\c{t}\u{a}, Olano, and Popa \cite[Conjecture~11.1]{MOP} for Hodge ideals of reduced divisors on smooth complex varieties. For a fixed divisor and a closed point with maximal ideal $\mathfrak m$, we give an explicit linear bound in $k+r$ for the order of approximation needed to control the $k$-th Hodge ideal modulo $\mathfrak m^r$.
\par\vspace{3pt}\noindent\textit{Keywords.} Hodge ideals, $\mathfrak m$-adic approximation, $V$-filtration, Thom--Sebastiani theorem.
\end{abstract}

\maketitle
\tableofcontents

\section{Introduction}\label{sec:intro}

Hodge ideals are important objects in the study of singularities \cite{MWYZ,MPH}. They measure the singularities of a divisor through the difference between the Hodge filtration and the pole order filtration. Throughout this paper, $X$ denotes a smooth complex algebraic variety of dimension $n$ and $D$ a reduced effective divisor on $X$.

Write $\mathcal O_X$ for the structure sheaf and $\mathcal O_X(*D)$ for its localization, the sheaf of functions with arbitrary poles along $D$. For $j\ge0$, let $\mathcal O_X(jD)$ be the subsheaf allowing poles of order at most $j$ along $D$. Write $F_k\mathcal O_X(*D)$ for the $k$-th piece of Saito's Hodge filtration \cite{SaiMHM}.

Musta\c{t}\u{a} and Popa \cite{MPH} define the $k$-th Hodge ideal $I_k(D)\subseteq\mathcal O_X$ by
\begin{equation}\label{eq:intro-hodge}
 F_k\mathcal O_X(*D)=I_k(D)\otimes_{\mathcal O_X}\mathcal O_X((k+1)D)
 \qquad(k\ge0).
\end{equation}
See \cref{sec:hodge-background} for the construction of the filtration.

An important approach to studying singularities is to investigate their behavior under high-order perturbations of their defining equations. For Hodge ideals, Musta\c{t}\u{a}, Olano, and Popa formulated the following conjecture. We write $\mathcal O_X(-B)$ for the ideal sheaf of a reduced effective divisor $B$.

\begin{conjecture}[{\cite[Conjecture~11.1]{MOP}}]\label{conj:approximation}
Let $X$ be a smooth complex algebraic variety, let $D$ be a reduced effective divisor on $X$, and let $x\in X$ be a closed point with ideal sheaf $\mathfrak m_x$. Fix an integer $k\ge0$. For every integer $r\ge1$, there is a positive integer $N$ such that every reduced effective divisor $D'$ on $X$ satisfies
\begin{equation}\label{eq:intro-conjecture}
 \mathcal O_X(-D')\subseteq\mathcal O_X(-D)+\mathfrak m_x^N
 \quad\Longrightarrow\quad
 I_k(D')\subseteq I_k(D)+\mathfrak m_x^r.
\end{equation}
\end{conjecture}

Using the summation theorem for multiplier ideals, Musta\c{t}\u{a}, Olano, and Popa \cite[Example~11.2]{MOP} established \cref{conj:approximation} for $k=0$. See \cref{subsec:multiplier} for the relation between $I_0(D)$ and multiplier ideals. In this paper, we settle the conjecture for all $k\geq 0$.

\phantomsection\label{thm:approx}
\begin{maintheorem}
\Cref{conj:approximation} holds in full generality.
\end{maintheorem}

Neither $D$ nor $D'$ is required to have isolated singularities. For fixed $X$, $D$, and $x$, the integer $N$ can be chosen to grow at most linearly in $k+r$, uniformly in $D'$. See \cref{sec:proof-main} for details.

\Cref{sec:graph} recalls the description of Hodge ideals in terms of the Kashiwara--Malgrange $V$-filtration.
In \cref{sec:auxiliary-sum} we introduce an auxiliary sum in independent variables and describe its joint filtration.
\Cref{sec:truncation} establishes the coefficient estimate used in \cref{sec:proof-main} to prove the \mainthmref{}.

\noindent\textbf{Acknowledgments and AI Declaration.} The authors used ChatGPT-6.2 Astra to assist
with checking calculations and mathematical arguments, working out certain details of proofs,
identifying relevant references, and improving the exposition of the manuscript. Lemma 4.1 was constructed by ChatGPT. While ChatGPT also suggested an inductive approach
to the main theorem, the main ideas involved in carrying out the induction and establishing the
results in Sections 2, 3, 4.2, 4.3 and 5 are due to the authors. All mathematical statements, proofs,
and references have been carefully checked by the authors, who take full responsibility for the
content of this paper. H. Zuo acknowledges support from NSFC (grant No. 12671056) and BJNSF
(grant No. 1252009).

\section{Hodge ideals and filtered graph modules}
\label{sec:graph}

\subsection{The Hodge filtration of a localization}
\label{sec:hodge-background}

Let \(D\) be a reduced effective divisor on a smooth complex algebraic
variety \(X\) of dimension \(n\), and let \(\mathscr D_X\) be the sheaf
of algebraic differential operators on \(X\). The localization along \(D\)
is
\[
 \mathcal O_X(*D)=\bigcup_{j\ge0}\mathcal O_X(jD),
\]
where \(\mathcal O_X(jD)\) consists of functions meromorphic along \(D\)
with pole order at most \(j\). Write \(U=X\setminus\operatorname{Supp}D\)
for the complement of the underlying closed set of \(D\), and let
\(j_U:U\hookrightarrow X\) be the inclusion. The localization is the
left \(\mathscr D_X\)-module underlying the direct image
\((j_U)_*\mathbb Q_U^H[n]\) in the theory of mixed Hodge modules.
Here \(\mathbb Q_U^H[n]\) is the constant Hodge module on \(U\), whose
underlying rational complex is the constant sheaf shifted by \(n\)
\cite[(2.17) and (4.2.11)]{SaiMHM}. Its direct image induces the
increasing Hodge filtration \(F_k\mathcal O_X(*D)\). For \(k\ge0\),
Saito's inclusion \(F_k\mathcal O_X(*D)\subseteq\mathcal O_X((k+1)D)\)
gives the ideal sheaf \(I_k(D)\) in \eqref{eq:intro-hodge}
\cite[Proposition~0.9]{SaiPole}.

At a closed point \(x\in X\), let \(\mathcal O_{X,x}\) be the ring of
germs of regular functions at \(x\). For a local equation
\(f\in\mathcal O_{X,x}\) of a reduced divisor \(D\) near \(x\), write
\(D_f=(f=0)\) for the divisor germ and set
\begin{equation}\label{eq:local-hodge-notation}
 I_k(f):=I_k(D)_x\subseteq\mathcal O_{X,x}.
\end{equation}
Thus \(I_k(f)\) is the stalk of the Hodge ideal of a divisor
representing \(D_f\). It depends only on the germ, since the Hodge ideals
restrict to open neighborhoods.

\subsection{Multiplier ideals}
\label{subsec:multiplier}

Let \(\Delta\) be an effective rational divisor on \(X\). For a proper
birational morphism \(\rho:W\to X\) with \(W\) smooth, the reduced
exceptional divisor is the sum of the prime divisors on \(W\) whose images
have codimension at least two in \(X\), each with coefficient one.
A reduced divisor on \(W\) has simple normal crossings if, at every point,
its local equation is a product of distinct members of a regular system of
parameters, up to a unit. We choose a log resolution \(\rho\) of \(\Delta\),
so that the reduced union of the exceptional divisor and the support of
\(\rho^*\Delta\) has simple normal crossings \cite[Section~2]{BudurJumping}.
The relative canonical divisor \(K_{W/X}\) records the vanishing of
the Jacobian determinant of \(\rho\). The brackets
\(\lfloor\ \rfloor\) round down the coefficients of the divisor.
With this notation the multiplier ideal is
\[
 \mathcal J(X,\Delta)
   =\rho_*\mathcal O_W\bigl(K_{W/X}-\lfloor\rho^*\Delta\rfloor\bigr).
\]
The multiplier ideal is independent of the chosen log resolution
\cite{BS}. The degree-zero Hodge ideal satisfies
\(I_0(D)=\mathcal J(X,(1-\varepsilon)D)\) for all sufficiently small
rational \(\varepsilon>0\) \cite[Proposition~10.1]{MPH}.
For the relation to the Hodge spectrum, see \cite{BudurSpectrum}.

Fix a log resolution \(\rho\) of \(D\). For sufficiently small rational
\(c>0\), every coefficient of
\(c\rho^*D\) is less than one, so \(\lfloor c\rho^*D\rfloor=0\).
The divisor \(K_{W/X}\) is effective and supported on exceptional
divisors. Thus \(\rho_*\mathcal O_W(K_{W/X})=\mathcal O_X\), since
functions regular off the exceptional image extend across its
codimension at least two in the smooth base \(X\).
In particular \(\mathcal J(X,cD)=\mathcal O_X\).

\subsection{Graph modules and their filtrations}
\label{subsec:graph-filtrations}

Let \(x\in D\) be a closed point and \(f\) a local equation of \(D\) at \(x\).
Put \(R=\mathcal O_{X,x}\), with maximal ideal \(\mathfrak m\), and
use \(I_k(f)\subseteq R\) as in \eqref{eq:local-hodge-notation}.
We work with algebraic varieties and their local rings throughout the proof.
The graph modules and their filtrations are defined on neighborhoods of
the point, and the formulas below are taken at the relevant stalks.

For the graph construction we shrink to an open neighborhood on which
\(f\) is regular. In \(Y=X\times\mathbb A^1_{\mathbb C}\), with last
coordinate \(t\), the graph embedding is \(i_f(z)=(z,f(z))\).
We write \(f\) also for its pullback to \(Y\). Put \(s=t-f\), a defining
equation of the graph, and \(\tau=\partial_t\), the normal derivative
in the graph coordinate. The ambient local ring is
\(T=\mathcal O_{Y,(x,0)}=R[t]_{(\mathfrak m,t)}=R[s]_{(\mathfrak m,s)}\).

The ordinary graph module \(\mathcal B_f=(i_f)_+\mathcal O_X\)
is the direct image of the structure sheaf as a left
\(\mathscr D_Y\)-module.
We use its realization at \((x,0)\) as the first local cohomology module with support
in the graph,
\[
 H^1_{(s)}(T)=T[s^{-1}]/T.
\]
The quotient records fractions with poles along \(s=0\) modulo regular
germs. Multiplication and differentiation act on these classes.
Let \(\delta_f=\delta(t-f)\) be the class of \((f-t)^{-1}\).
For a fraction \(a/s^b\) with \(b\ge1\), only the residue of \(a\) in
\(T/(s^b)\) contributes to its class. The natural map
\(R[s]/(s^b)\to T/(s^b)\) is an isomorphism because a denominator
invertible at \((x,0)\) has unit constant term in \(R\) and remains
invertible modulo \(s^b\). Thus each class has a unique finite principal
part with coefficients in \(R\). Since \(\tau^j\delta_f\) is the class of
\(j!(f-t)^{-j-1}\) for \(j\ge0\), these classes give a free \(R\)-basis.

The Hodge-ideal formula uses vectors in \(\mathcal B_f\). To apply the
Thom--Sebastiani theorem with the two filtrations considered below, we
also use the algebraic partial microlocalization, obtained by inverting
\(\tau\) on the \(R[\tau]\)-module \(\mathcal B_f\). In this way the two
modules have the \(R\)-module presentations
\[
  \mathcal B_f=R[\tau]\delta_f,
  \qquad
  \widetilde{\mathcal B}_f=R[\tau,\tau^{-1}]\delta_f.
\]
The Laurent sums in the microlocalization are finite. Let \(\xi\) be a
local vector field on the base, acting as a derivation on \(R\).
For \(b\in R\) and \(j\in\mathbb Z\), the actions
on the microlocalized module are
\begin{equation}
\label{eq:graph-action}
  \begin{split}
    t(b\tau^j\delta_f)&=fb\tau^j\delta_f-jb\tau^{j-1}\delta_f,\\
    \xi(b\tau^j\delta_f)&=\xi(b)\tau^j\delta_f
                         -\xi(f)b\tau^{j+1}\delta_f.
  \end{split}
\end{equation}
For the first formula, \((t-f)\delta_f=0\) and the commutator
\([\tau,t]=\tau t-t\tau=1\) give \(t\tau^j=\tau^jt-j\tau^{j-1}\)
for \(j\ge0\).
For the second, \(\xi\) acts with \(t\) fixed and commutes with \(\tau\).
Differentiation of the representative of \(\delta_f\) gives
\[
 \xi\bigl((f-t)^{-1}\bigr)
 =-\xi(f)(f-t)^{-2}
 =-\xi(f)\,\partial_t\bigl((f-t)^{-1}\bigr).
\]
The Leibniz rule then accounts for the derivative of the coefficient \(b\).
After microlocalization, \(t\tau^{-1}=\tau^{-1}t+\tau^{-2}\) follows by
multiplying the commutator identity on both sides by \(\tau^{-1}\).
This identity gives the same formula for negative \(j\) by induction,
and \(\xi\) still commutes with every integral power of \(\tau\).
For \(p\in\mathbb Z\), we normalize the increasing filtration by
\[
  F_p\widetilde{\mathcal B}_f=\bigoplus_{j\le p} R\tau^j\delta_f,
  \qquad F_p\mathcal B_f=\mathcal B_f\cap F_p\widetilde{\mathcal B}_f.
\]
For a base of dimension \(d\), this is the filtration indexed by
\(F_{p-d}\) in \cite[(1.1.4)]{MSS}. Our section and equation references
to \cite{MSS} use its arXiv version. The normalization in
\cite[\S\,1.3]{JKSY} already places the graph generator in degree zero.

The Kashiwara--Malgrange filtration \(V\) on \(\mathcal B_f\) is taken along
the smooth hypersurface \(H=(t=0)\subset Y\) (see \cite[Section~1]{BudurV}). Write
\(V^0\mathscr D_Y\) for the subring of differential operators preserving every power
\((t)^j\) of the ideal of \(H\), for \(j\ge0\). In \'{e}tale coordinates
\(z_1,\ldots,z_n\) on the base, the subring is generated by coefficient
functions, the base derivatives \(\partial_{z_i}\), and \(t\partial_t\).
Indeed, by moving the coefficients to the left with the Leibniz rule,
we write a differential operator as
\(P=\sum_{\beta,j}a_{\beta j}(z,t)\partial_z^\beta\partial_t^j\), where
\(j\ge0\) and \(\partial_z^\beta=\prod_{i=1}^n\partial_{z_i}^{\beta_i}\)
for \(\beta\in\mathbb Z_{\ge0}^n\).
Its preservation of every \((t)^r\) is equivalent to divisibility of
each \(a_{\beta j}\) by \(t^j\). To see the necessity, let \(d\) be the
largest normal derivative order in the expression. Each commutator
\([P,t]=Pt-tP\) increases by one the amount by which \(P\) raises
the powers of \((t)\). Taking \(d\) such commutators gives
\(d!\sum_\beta a_{\beta d}\partial_z^\beta\), with image in \((t)^d\).
Applying it to base monomials and inducting on their degree shows that
every \(a_{\beta d}\) lies in \((t)^d\). The terms of normal order \(d\)
now preserve the powers of \((t)\), so subtracting them allows downward
induction on \(d\). Divisibility suffices because \(\partial_t^j\) can
lower the order in \(t\) by at most \(j\). Finally \(t^j\partial_t^j\)
is the polynomial \(\prod_{i=0}^{j-1}(t\partial_t-i)\) in \(t\partial_t\),
as follows by induction using \([\partial_t,t]=1\).

In our convention,
\(V^\alpha\mathcal B_f\), for \(\alpha\in\mathbb Q\), is a locally
finitely generated \(V^0\mathscr D_Y\)-submodule. The filtration is
decreasing, meaning that higher indices give smaller submodules, and
exhaustive, meaning that their union is the whole module. It is discrete
and left-continuous, so only finitely many jumps occur in each bounded
interval at the stalk, and
\(V^\alpha\mathcal B_f=\bigcap_{\beta<\alpha}V^\beta\mathcal B_f\).
Discreteness leaves an interval immediately to the left of \(1\) on
which the filtration is constant. By left continuity this constant
piece is \(V^1\mathcal B_f\). Fix a rational \(\varepsilon_f\in(0,1)\)
such that \(1-\varepsilon_f\) belongs to this interval. Then
\begin{equation}\label{eq:gap}
 V^{1-\varepsilon_f}\mathcal B_f=V^1\mathcal B_f.
\end{equation}

Put
\[
 V^{>\alpha}\mathcal B_f=\bigcup_{\beta>\alpha}V^\beta\mathcal B_f,
 \qquad
 \operatorname{Gr}_V^\alpha\mathcal B_f
       =V^\alpha\mathcal B_f/V^{>\alpha}\mathcal B_f.
\]
The defining conditions include
\[
 tV^\alpha\mathcal B_f\subseteq V^{\alpha+1}\mathcal B_f,\qquad
 \tau V^\alpha\mathcal B_f\subseteq V^{\alpha-1}\mathcal B_f,
\]
with equality in the first inclusion for \(\alpha>0\).
The index is normalized so that \(\tau t-\alpha\) acts locally nilpotently
on \(\operatorname{Gr}_V^\alpha\mathcal B_f\), meaning that some power
kills each local element of that graded piece. The filtration extends
to indices in \(\mathbb R\) by the same left-continuity convention.

On the microlocalization, the filtration is defined by the ordinary pieces
and the inverse normal derivatives,
\[
 V^\alpha\widetilde{\mathcal B}_f
    =\sum_{i\ge0}\tau^{-i}V^{\alpha-i}\mathcal B_f
 \qquad\text{\cite[\S\,1.1]{MSS}}.
\]
For a module \(M\) equipped with the two filtrations \(F\) and \(V\),
we abbreviate the joint piece \(F_pM\cap V^\alpha M\) by \(F_pV^\alpha M\).
On the microlocalization, multiplication by \(\tau^\ell\) shifts the
two filtrations by
\begin{equation}
\label{eq:micro-shift}
  \tau^\ell(F_p V^\alpha \widetilde{\mathcal B}_f)
      =F_{p+\ell}V^{\alpha-\ell}\widetilde{\mathcal B}_f
      \qquad(\ell\in\mathbb Z).
\end{equation}
A map \(\psi:M_1\to M_2\) is filtered for \(V\) if it sends each
\(V^\lambda M_1\) into \(V^\lambda M_2\). It is strict at \(\lambda\)
if \(\psi(V^\lambda M_1)=\psi(M_1)\cap V^\lambda M_2\).
The corresponding definitions for \(F\) use the increasing pieces \(F_p\).
The inclusion of the usual graph module in its microlocalization is
filtered for \(F\) and \(V\). For \(\lambda<1\) it satisfies
\begin{equation}
\label{eq:strict-micro}
  \mathcal B_f\cap F_pV^\lambda\widetilde{\mathcal B}_f
       =F_pV^\lambda\mathcal B_f.
\end{equation}
The \(F\)-part of \eqref{eq:micro-shift} follows by adding \(\ell\) to
every Laurent exponent, and the \(V\)-part is \cite[(1.1.8)]{MSS}.
Applying the inverse shift \(\tau^{-\ell}\) identifies the image of
the intersection with the intersection of the images. For
\eqref{eq:strict-micro}, intersecting
\(F_p\widetilde{\mathcal B}_f\) with \(\mathcal B_f\) retains precisely
the exponents \(0\le j\le p\). Strictness for the specified \(V\)-pieces
gives \(\mathcal B_f\cap V^\lambda\widetilde{\mathcal B}_f
=V^\lambda\mathcal B_f\) by \cite[\S\,1.1]{MSS}. Intersecting these two
identities gives the claimed
joint piece.

We use this strictness after subtracting the negative powers. The subtraction
preserves membership in \(V^\lambda\) if the negative part also lies in
\(V^\lambda\).

By \cite[Theorem~0.1]{BS}, for \(\alpha>0\) an element \(a\delta_f\),
with \(a\in R\), lies in
\(V^\alpha\mathcal B_f\) if and only if \(a\) belongs to the multiplier
ideal of \((\alpha-\epsilon)\operatorname{div}(f)\) for \(0<\epsilon\ll1\).
Here \(\operatorname{div}(f)\) is the divisor cut out by \(f\).
By \cref{subsec:multiplier}, the multiplier ideal of a sufficiently small
positive multiple of this divisor is the structure sheaf.
Thus there is a positive rational \(\eta_0\)
such that \(R\delta_f\subseteq V^{\eta_0}\mathcal B_f\). For every \(i\ge1\),
\eqref{eq:micro-shift} and the filtered inclusion give
\[
 R\tau^{-i}\delta_f
 \subseteq \tau^{-i}V^{\eta_0}\widetilde{\mathcal B}_f
 =V^{\eta_0+i}\widetilde{\mathcal B}_f
 \subseteq V^1\widetilde{\mathcal B}_f .
\]
Taking the direct sum of negative powers gives
\begin{equation}
\label{eq:negative-F}
  F_{-1}\widetilde{\mathcal B}_f
  =\bigoplus_{i\ge1}R\tau^{-i}\delta_f
  \subseteq V^1\widetilde{\mathcal B}_f.
\end{equation}

For the analogous comparison of multiplier ideals and the \(V\)-filtration
for arbitrary closed subschemes of a smooth variety, see
\cite[Theorem~1]{BMS}.

For \(k\ge0\), the Hodge ideal \(I_k(f)\) is the image of the
\(R\)-linear map \(\Theta_{f,k}:F_k\mathcal B_f\to R\) on the following
joint filtration piece.
\begin{equation}
\label{eq:theta}
  I_k(f)=\Theta_{f,k}(F_kV^1\mathcal B_f),
  \qquad
  \Theta_{f,k}\!\left(\sum_{j=0}^{k} b_j\tau^j\delta_f\right)
          =\sum_{j=0}^{k} j! f^{k-j}b_j.
\end{equation}
This is \cite[Theorem~A$'$]{MPV} in the reduced coefficient-one case.

\section{Joint generation for an auxiliary sum}
\label{sec:auxiliary-sum}

We apply the graph-module description to a sum of functions in independent
variables. This retains the filtration of the fixed germ \(f\) as one
factor and lets us use explicit weights on the other factor.

Choose integers \(q\ge2\) and \(L\ge2\), and let \(y=(y_1,\ldots,y_q)\) be
coordinates on \(\mathbb A^q_{\mathbb C}\). In coefficient expressions
such as \(b(x,y)\), \(x\) denotes the base variables. Put
\[
 \mathcal O_y=\mathbb C[y]_{(y_1,\ldots,y_q)},\qquad
 S=\mathcal O_{X\times\mathbb A^q_{\mathbb C},(x,0)}
    =R[y]_{(\mathfrak m,y_1,\ldots,y_q)},\qquad
 \mathfrak n_y=(y_1,\ldots,y_q)S .
\]
For a multi-index \(\nu=(\nu_1,\ldots,\nu_q)\in\mathbb Z_{\ge0}^q\), use
\(y^\nu=\prod_{i=1}^q y_i^{\nu_i}\) and \(|\nu|=\sum_{i=1}^q\nu_i\).
Set
\[
  h_L=\sum_{i=1}^{q}y_i^L,\qquad \Phi_L=f+h_L.
\]
The polynomial \(h_L\) is weighted
homogeneous of degree one for the weights \(w_i=1/L\), meaning that each
monomial \(y_1^{\nu_1}\cdots y_q^{\nu_q}\) occurring in it satisfies
\(\sum_i w_i\nu_i=1\). The derivatives of \(h_L\) are \(Ly_i^{L-1}\),
so their common zero set is the origin and the critical point is isolated.
Each of these derivatives also equals
\(\partial_{y_i}\Phi_L\). If an irreducible factor \(d\) occurred with
multiplicity at least two in \(\Phi_L\), differentiating a factorization
\(\Phi_L=d^2u\) would show that \(d\) divides every \(Ly_i^{L-1}\).
The parameters \(y_1,y_2\) are nonassociated prime elements of \(S\),
so this is impossible.

When we restrict the divisor of \(\Phi_L\) to graphs in
\cref{sec:proof-main}, each \(y_i\) maps to a multiple of a local
parameter at \(x\). Thus, for a given integer precision \(r\ge1\), terms of total
\(y\)-degree at least \(r\) have images in \(\mathfrak m^r\).
Write \(I_k(\Phi_L)\) for the Hodge ideal of \((\Phi_L=0)\) at
\((x,0)\) and \(I_k(f)S\) for the ideal of \(S\) generated by
the pullbacks of elements of \(I_k(f)\).

\begin{lemma}\label{lem:added-variables-estimate}
Let \(k\ge0\) and \(r\ge1\). If \(L>k+r\) and \((k+r+q-1)/L<\varepsilon_f\), then
\begin{equation}\label{eq:added-variables-estimate}
 I_k(\Phi_L)\subseteq I_k(f)S+\mathfrak n_y^r.
\end{equation}
\end{lemma}

\subsection{Reduction to coefficient vectors}

To check \eqref{eq:added-variables-estimate}, we pass to the quotient by
\(\mathfrak n_y^r\). Every denominator inverted in \(S\) has constant
term a unit of \(R\) when viewed as a polynomial in \(y\). Its image
in \(R[y]/(y_1,\ldots,y_q)^r\) is therefore a unit, since the terms
of positive \(y\)-degree form a nilpotent ideal in that quotient. This gives
\begin{equation}\label{eq:taylor-quotient}
 J_r=\mathbb C[y_1,\ldots,y_q]/(y_1,\ldots,y_q)^r,
 \qquad S/\mathfrak n_y^r\simeq R\otimes_{\mathbb C}J_r.
\end{equation}
A bar denotes reduction modulo \(\mathfrak n_y^r\) under this identification.
Every \(b\in S\) has a unique residue represented by a polynomial of
total \(y\)-degree less than \(r\).
\[
 \overline b=\sum_{|\nu|\le r-1}b_\nu(x)y^\nu,\qquad b_\nu(x)\in R.
\]
The residue classes of the monomials \(y^\nu\) with \(|\nu|\le r-1\)
form a \(\mathbb C\)-basis of \(J_r\), so they also form an \(R\)-basis
of \(S/\mathfrak n_y^r\). If \(b\in I_k(f)S\), write
\(b=\sum_i a_i(x)c_i(x,y)\) with \(a_i\in I_k(f)\) and \(c_i\in S\).
Every coefficient of \(\overline b\) in this basis is an \(R\)-linear
combination of the \(a_i\), and hence belongs to \(I_k(f)\). Conversely,
a truncated polynomial whose coefficients lie in \(I_k(f)\) already has
a representative in \(I_k(f)S\), namely its finite monomial expansion.
This proves
\[
 \frac{I_k(f)S+\mathfrak n_y^r}{\mathfrak n_y^r}
 =I_k(f)\otimes_{\mathbb C}J_r
 \subseteq R\otimes_{\mathbb C}J_r.
\]
Thus \eqref{eq:added-variables-estimate} is equivalent to \(b_\nu(x)\in I_k(f)\)
for every \(b\in I_k(\Phi_L)\) and every \(\nu\) with \(|\nu|\le r-1\).

For either \(g=h_L\) or \(g=\Phi_L\), use the graph-module and filtration
constructions of \cref{sec:graph} with \(g\) in place of \(f\), over
\(\mathcal O_y\) and \(S\), respectively. In particular
\(\delta_g\) denotes the graph generator and \(\Theta_{g,k}\) the map
defined by \eqref{eq:theta} with \(g\) in place of \(f\).
Since \(\Phi_L\) defines a reduced divisor, this formula gives
\(I_k(\Phi_L)=\Theta_{\Phi_L,k}(F_kV^1\mathcal B_{\Phi_L})\).
Thus for each \(b\in I_k(\Phi_L)\) there is a vector \(w\) with
coefficients \(v_j(x,y)\in S\) satisfying
\begin{equation}\label{eq:auxiliary-representative}
 \begin{aligned}
 w&=\sum_{j=0}^k v_j(x,y)\tau^j\delta_{\Phi_L}
         \in F_k V^1\mathcal B_{\Phi_L},\\
 b&=\Theta_{\Phi_L,k}(w)=\sum_{j=0}^k j!\,\Phi_L^{k-j}v_j(x,y).
 \end{aligned}
\end{equation}
Truncate the coefficients and use the graph generator for \(f\), setting
\[
 \overline w=\sum_{j=0}^k \overline{v_j(x,y)}\tau^j\delta_f
        \in F_k\mathcal B_f\otimes_{\mathbb C}J_r.
\]
Since \(\Phi_L-f=h_L\in\mathfrak n_y^L\subseteq\mathfrak n_y^r\) for
\(L\ge r\), the two equations represent the same element of the coefficient
quotient. Reduction acts on each product \(\Phi_L^{k-j}v_j(x,y)\)
by replacing its two factors with \(f^{k-j}\) and
\(\overline{v_j(x,y)}\). Write \(\operatorname{id}_{J_r}\) for the identity
map on \(J_r\). It follows that
\begin{equation}\label{eq:theta-quotient}
 \overline b
   =\sum_{j=0}^k j!\,f^{k-j}\overline{v_j(x,y)}
   =(\Theta_{f,k}\otimes\operatorname{id}_{J_r})(\overline w).
\end{equation}
To make the required condition on \(\overline w\) explicit, write
\(\overline{v_j(x,y)}=\sum_{|\nu|\le r-1}v_{j,\nu}(x)y^\nu\) and put
\(w_\nu=\sum_{j=0}^k v_{j,\nu}(x)\tau^j\delta_f\). Then
\(\overline w=\sum_{|\nu|\le r-1}w_\nu y^\nu\), and
\eqref{eq:theta-quotient} gives \(b_\nu=\Theta_{f,k}(w_\nu)\).
If every \(w_\nu\) lies in \(F_kV^1\mathcal B_f\), each \(b_\nu\)
belongs to \(I_k(f)\) by \eqref{eq:theta}. It therefore suffices
to put the entire truncated vector \(\overline w\) in
\(F_kV^1\mathcal B_f\otimes_{\mathbb C}J_r\). We establish this in
\cref{sec:truncation} after describing generators for the relevant
filtration pieces of the graph module of \(\Phi_L\).

\subsection{Lifting the joint filtration}

The two summands of \(\Phi_L\) involve separate sets of variables, so we
first take the external product of their graph modules. The map to the
graph module of the sum identifies the normal derivatives of those factors.

Let \(\operatorname{pr}_1,\operatorname{pr}_2\) be the projections
from \(X\times\mathbb A^q_{\mathbb C}\) to \(X\) and
\(\mathbb A^q_{\mathbb C}\), respectively. For module sheaves
\(\mathscr M,\mathscr P\) on the two factors, their external product is
\[
 \mathscr M\boxtimes\mathscr P
 =\operatorname{pr}_1^*\mathscr M
     \otimes_{\mathcal O_{X\times\mathbb A^q_{\mathbb C}}}
       \operatorname{pr}_2^*\mathscr P .
\]
Here each pullback is the inverse-image sheaf extended to the structure
sheaf of the product. For the graph modules and their filtration pieces,
we form this product on the sheaves of modules over the base structure
sheaves and then take its stalk at \((x,0)\). We use the same symbol
\(\boxtimes\) for this stalk, whose coefficients lie in \(S\).
On the stalks the construction is tensor product over \(\mathbb C\)
followed by localization from \(R\otimes_{\mathbb C}\mathcal O_y\)
to \(S\). It is exact in each factor by exactness of tensor product
over a field and of localization.
Let \(t_1,t_2\) be the graph coordinates of the two factors, and let
\(\tau_1=\partial_{t_1}\), \(\tau_2=\partial_{t_2}\), and
\(\tau=\partial_t\) act on the graph modules of \(f\), \(h_L\), and
\(\Phi_L\), respectively. Their microlocalizations are
\begin{align*}
 M=\widetilde{\mathcal B}_f&=R[\tau_1,\tau_1^{-1}]\delta_f,\\
 P=\widetilde{\mathcal B}_{h_L}&=\mathcal O_y[\tau_2,\tau_2^{-1}]\delta_{h_L},\\
 \widetilde{\mathcal B}_{\Phi_L}&=S[\tau,\tau^{-1}]\delta_{\Phi_L}.
\end{align*}
Write \(A=M\boxtimes P\). Define the \(S\)-linear map
\(\eta:A\to\widetilde{\mathcal B}_{\Phi_L}\) on Laurent monomials,
with \(b\in R\), \(c\in\mathcal O_y\), and \(i,j\in\mathbb Z\), by
\begin{equation}
\label{eq:ts-eta}
  \eta\bigl(b\tau_1^i\delta_f\boxtimes c\tau_2^j\delta_{h_L}\bigr)
          =bc\tau^{i+j}\delta_{\Phi_L}.
\end{equation}

Put \(e=\delta_f\boxtimes\delta_{h_L}\) and \(e_{i,j}=\tau_1^i\tau_2^j e\).
The graph presentations express both factors as direct sums of copies
of their coefficient rings. After pullback and tensor product, each pair
of summands gives a copy of \(S\) with basis element \(e_{i,j}\).
Thus \(A=S[\tau_1^{\pm1},\tau_2^{\pm1}]e\), and
\(\eta(P_0(\tau_1,\tau_2)e)=P_0(\tau,\tau)\delta_{\Phi_L}\) for any Laurent
polynomial \(P_0\) with coefficients in \(S\). In particular, \(\eta\) is
surjective since \(\tau^j\delta_{\Phi_L}=\eta(e_{j,0})\) for every
\(j\in\mathbb Z\). Multiplication by the two Laurent variables gives
\[
 \begin{aligned}
 (\tau_1-\tau_2)e_{i,j}&=e_{i+1,j}-e_{i,j+1},\\
 \eta\bigl((\tau_1-\tau_2)e_{i,j}\bigr)
   &=\tau^{i+j+1}\delta_{\Phi_L}-\tau^{i+j+1}\delta_{\Phi_L}=0.
 \end{aligned}
\]
Conversely, \(P_0(\tau,\tau)=0\) implies that \(P_0(u,v)\) is divisible
by \(u-v\) in \(S[u^{\pm1},v^{\pm1}]\). To see this, multiply by a
monomial unit \(u^av^b\) to clear the negative exponents and write
\(Q(u,v)=u^av^b P_0(u,v)\in S[u,v]\). Its division by the monic
polynomial \(u-v\) in \(S[v][u]\) has remainder \(Q(v,v)\), which
vanishes by the assumption on \(P_0\). If \(Q=(u-v)H\), then
\(P_0=(u-v)u^{-a}v^{-b}H\) in the Laurent polynomial ring. The resulting
unfiltered \(S\)-module description is
\[
 K:=\ker\eta=(\tau_1-\tau_2)A,
 \qquad A/K\simeq\widetilde{\mathcal B}_{\Phi_L}.
\]

The truncation requires lifts that retain the \(F\)- and \(V\)-bounds
simultaneously. For an exact sequence of maps filtered for \(F\) and \(V\),
bistrict exactness means that the sequence remains exact on every joint
piece \(F_pV^\alpha\). Bistrictness of the quotient sequence supplies
the simultaneous lifts.

\begin{lemma}
\label{lem:joint-lifting}
For every \(k\in\mathbb Z\) and \(\lambda\in\mathbb Q\),
\begin{equation}
\label{eq:joint-lift}
  F_kV^\lambda\widetilde{\mathcal B}_{\Phi_L}
     =\sum_{\substack{p+a\le k\\\alpha+\beta\ge\lambda}}
       \eta\bigl(F_pV^\alpha M\boxtimes F_aV^\beta P\bigr),
\end{equation}
where \(p,a\in\mathbb Z\) and \(\alpha,\beta\in\mathbb Q\).
\end{lemma}

\begin{proof}
On \(A\), the filtrations induced individually by the two factors are
\[
 \begin{aligned}
 F^{(1)}_p A&=F_pM\boxtimes P,& F^{(2)}_a A&=M\boxtimes F_aP,\\
 V_{(1)}^\alpha A&=V^\alpha M\boxtimes P,&
 V_{(2)}^\beta A&=M\boxtimes V^\beta P.
 \end{aligned}
\]
The filtrations \(F,V\) of the external product are their respective
convolutions.
\[
 F_k A=\sum_{p+a\le k} F_pM\boxtimes F_aP,
 \qquad V^\lambda A=\sum_{\alpha+\beta\ge\lambda} V^\alpha M\boxtimes V^\beta P.
\]
In the indexing of \cite[(1.1.4)]{MSS}, the bound on
convolution indices is
\[
  (p-n)+(a-q)\le k-(n+q),
\]
which becomes \(p+a\le k\) in our normalization.

We use compatibility of filtrations in the sense of
\cite[\S\,1]{Sai}. For a family of \(m\) filtrations of a module \(A\),
this means that any choice of one step \(E_i\subseteq A\) from each
filtration extends to a commuting diagram with positions indexed by
\(\{-1,0,1\}^m\). The all-zero position is \(A\), and the position
with \(-1\) in the \(i\)-th coordinate and zero elsewhere is \(E_i\),
with its given inclusion into \(A\). Each line in a coordinate
direction is a short exact sequence. In particular the lattice
generated by any finite collection of filtration steps under
sums and intersections is distributive
\cite[Remark~1.2.15]{Sai}.

The four individual filtrations are compatible by exactness of the
external product in either factor. Compatibility persists after adjoining
the convolution filtrations, as in \cite[Remark~1.3 and Lemma~1.4]{MSS}.
For each pair of \(F\)-indices, separate exactness gives
\[
 F_pM\boxtimes F_aP=F^{(1)}_pA\cap F^{(2)}_aA .
\]
Indeed, \(F^{(2)}_aA\) is the kernel of the map
\(A\to M\boxtimes(P/F_aP)\), and the restriction of this map to
\(F^{(1)}_pA\) factors through the inclusion
\(F_pM\boxtimes(P/F_aP)\hookrightarrow M\boxtimes(P/F_aP)\).
The same argument gives
\(V^\alpha M\boxtimes V^\beta P=V_{(1)}^\alpha A\cap V_{(2)}^\beta A\).

Take \(z\in F_kA\cap V^\lambda A\). In each of the two convolution
sums there is a finite set of summands whose sum contains \(z\).
Call these summands \(H_1,\ldots,H_s\) and \(G_1,\ldots,G_t\),
respectively. Each is an intersection of two individual filtration
steps. The lattice generated by these finitely many steps is distributive
by \cite[Remark~1.2.15]{Sai}. In that lattice,
\[
 \left(\sum_{i=1}^s H_i\right)\cap
 \left(\sum_{j=1}^t G_j\right)
   =\sum_{i=1}^s\sum_{j=1}^t(H_i\cap G_j).
\]
This puts \(z\) in the sum of intersections of four individual
steps. Every such intersection is contained in both convolutions, so
the reverse inclusion holds as well.

For fixed \(p,a,\alpha,\beta\), put \(U=F_pM\cap V^\alpha M\) and
\(W=F_aP\cap V^\beta P\). An intersection inside one factor commutes
with external product by exactness. For example, the exact sequence
\[
 0\longrightarrow U
 \xrightarrow{\ u\mapsto(u,u)\ } F_pM\oplus V^\alpha M
   \xrightarrow{\ (u_1,u_2)\mapsto u_1-u_2\ }
   F_pM+V^\alpha M\longrightarrow0
\]
identifies \(F^{(1)}_pA\cap V_{(1)}^\alpha A\) with \(U\boxtimes P\)
after taking the external product with \(P\). The corresponding
intersection on the second factor is \(M\boxtimes W\). The restriction of
\(A\to M\boxtimes(P/W)\) to \(U\boxtimes P\) has kernel \(U\boxtimes W\)
because \(U\boxtimes(P/W)\to M\boxtimes(P/W)\) is injective.
Thus the intersection of all four steps is \(U\boxtimes W\).
Together these identities give
\begin{align*}
 F_k A\cap V^\lambda A
   &=\sum_{\substack{p+a\le k\\\alpha+\beta\ge\lambda}}
      \bigl(F^{(1)}_p A\cap F^{(2)}_a A\cap
                     V_{(1)}^\alpha A\cap V_{(2)}^\beta A\bigr)\\
   &=\sum_{\substack{p+a\le k\\\alpha+\beta\ge\lambda}}
       (F_pM\cap V^\alpha M)\boxtimes(F_aP\cap V^\beta P).
\end{align*}
The weak inequalities describe the same convolutions as equalities.
If \(p+a<k\), increasing \(p\) to \(k-a\) enlarges \(F_pM\).
If \(\alpha+\beta>\lambda\), decreasing \(\beta\) to
\(\lambda-\alpha\) enlarges \(V^\beta P\). The real indices in the
convolution can be reduced to rational ones. At a nonrational index the
discrete, rationally indexed jumps leave an interval of constant steps,
so a rational index at least as large represents the same \(V\)-piece.
Rational indices can be left unchanged, and increasing the other indices
in this way preserves the inequality \(\alpha+\beta\ge\lambda\).

For the passage to the quotient, apply \cite[(1.2.3)--(1.2.7)]{MSS}
to the structure sheaves on the two factors, with functions \(f\) and \(h_L\).
These sheaves underlie constant Hodge modules and satisfy the coherence
and strictness hypotheses \cite[(1.1.5)--(1.1.7)]{MSS}. The action of
\(t_1+t_2\) on \(e_{i,j}\) is
\[
 (t_1+t_2)e_{i,j}
   =\Phi_L e_{i,j}-i e_{i-1,j}-j e_{i,j-1}.
\]
Applying \(\eta\) gives the action of \(t\) on
\(\tau^{i+j}\delta_{\Phi_L}\). This action descends to \(A/K\)
because \(t_1+t_2\) commutes with \(\tau_1-\tau_2\). The quotient
filtrations from \cite[(1.2.7)]{MSS} satisfy
\[
 \eta(F_k A)=F_k\widetilde{\mathcal B}_{\Phi_L},\qquad
 \eta(V^\lambda A)=V^\lambda\widetilde{\mathcal B}_{\Phi_L}.
\]
These identities give a representative for each individual filtration
bound. A common representative comes from compatibility with the
two-step filtration whose nontrivial step is \(K\), as supplied by the
bistrictness assertion following (1.2.7) of \cite{MSS}. Distributivity
for \(F_kA,V^\lambda A,K\) gives
\[
 (F_k A+K)\cap(V^\lambda A+K)=(F_k A\cap V^\lambda A)+K.
\]
More explicitly, let \(w\) lie in the two quotient filtration pieces.
Choose \(z_F\in F_kA\) and \(z_V\in V^\lambda A\) with
\(\eta(z_F)=w=\eta(z_V)\). Since \(z_F-z_V\in K\), the element \(z_F\)
belongs to the intersection on the left of the last identity.
Consequently \(z_F=z_0+z_K\) for some
\(z_0\in F_kA\cap V^\lambda A\) and \(z_K\in K\).
This gives the common lift \(\eta(z_0)=w\). Conversely, the image
of a common lift lies in each quotient piece. Hence
\[
 \eta(F_k A\cap V^\lambda A)
    =\eta(F_k A)\cap\eta(V^\lambda A)
    =F_kV^\lambda\widetilde{\mathcal B}_{\Phi_L}.
\]
Taking the image of the preceding convolution identity gives
\eqref{eq:joint-lift}.
\end{proof}

\subsection{The weighted homogeneous factor}

The first factor in \eqref{eq:joint-lift} keeps track of the joint filtration
on the fixed germ \(f\). We expand the second factor using the monomial
weights of \(h_L\), which give a numerical bound for each term of a lift.

Let \(\mathscr D_y\) be the ring of differential operators
at the origin of \(\mathbb A^q_{\mathbb C}\). For a multi-index
\(\mu\in\mathbb Z_{\ge0}^q\), put
\(\partial_y^\mu=\partial_{y_1}^{\mu_1}\cdots\partial_{y_q}^{\mu_q}\).
The order piece \(F_d\mathscr D_y\) consists of finite sums of
\(\mathcal O_y\)-multiples of \(\partial_y^\mu\) with \(|\mu|\le d\),
and is zero for \(d<0\). For a monomial \(y^\nu\) and \(c\in\mathbb Q\),
put
\[
 \rho_L(\nu)=\sum_{i=1}^q\frac{\nu_i+1}{L}=\frac{|\nu|+q}{L},\qquad
 \mathcal O_y^{\ge c}=\bigl(y^\nu\mid \rho_L(\nu)\ge c\bigr).
\]
The value \(\rho_L(\nu)\) is the weight of the monomial times the
coordinate volume form \(dy_1\wedge\cdots\wedge dy_q\), where each
\(dy_i\) has the same weight as \(y_i\). The parentheses in
\(\mathcal O_y^{\ge c}\) denote the ideal generated by the displayed
monomials.
The condition \(\rho_L(\nu)\ge c\) is equivalent to
\(|\nu|\ge Lc-q\). Since total degrees are nonnegative integers, this
gives
\[
 \mathcal O_y^{\ge c}
   =(y_1,\ldots,y_q)^{\max\{0,\lceil Lc-q\rceil\}}.
\]
In particular the monomials of that degree give a finite generating set.
For \(h_L\), the weighted homogeneous generation formula
\cite[\S\,2.5, (2.29)]{JKSY} can be proved directly over the polynomial
ring. We show that for every \(a\in\mathbb Z\) and \(\beta\in\mathbb Q\),
\begin{equation}
\label{eq:weighted-gen}
 F_aV^\beta P
     =\sum_{\ell\le a} F_{a-\ell}\mathscr D_y
         \bigl(\mathcal O_y^{\ge\beta+\ell}\tau_2^\ell\delta_{h_L}\bigr).
\end{equation}

First work on \(P_0=\mathbb C[y][\tau_2,\tau_2^{-1}]\delta_{h_L}\).
The following vectors form a \(\mathbb C\)-basis of \(P_0\).
\[
 e_{\nu,\mu,\ell}=\partial_y^\mu(y^\nu\tau_2^\ell\delta_{h_L}),
 \qquad 0\le\nu_i\le L-2,\quad
 \mu\in\mathbb Z_{\ge0}^q,\quad \ell\in\mathbb Z.
\]
By \eqref{eq:graph-action}, the highest power of \(\tau_2\) in
\(e_{\nu,\mu,\ell}\) has term
\[
 (-L)^{|\mu|}y^{\nu+(L-1)\mu}\tau_2^{\ell+|\mu|}\delta_{h_L}.
\]
For a fixed highest exponent, these coefficient monomials are distinct.
Indeed, division of each exponent of \(y\) by \(L-1\) recovers \(\nu\)
as the remainder and \(\mu\) as the quotient. This proves linear
independence by considering the highest \(\tau_2\)-exponent in a finite
linear relation.

For spanning, write \(\mathbf e_i\) for the \(i\)-th coordinate vector.
If a monomial \(y^\kappa\) has \(\kappa_i\ge L-1\), set
\(\sigma=\kappa-(L-1)\mathbf e_i\). Then \eqref{eq:graph-action} gives
\[
 y^\kappa\tau_2^\ell\delta_{h_L}
   =\frac{1}{L}\left(
      \sigma_i y^{\sigma-\mathbf e_i}\tau_2^{\ell-1}\delta_{h_L}
      -\partial_{y_i}(y^\sigma\tau_2^{\ell-1}\delta_{h_L})
    \right),
\]
where the first term is omitted if \(\sigma_i=0\). The monomials on the
right have smaller total \(y\)-degree, and applying \(\partial_{y_i}\)
to a basis vector increases \(\mu_i\) by one. Induction on
\(|\kappa|\), starting with the vectors for \(\mu=0\), proves spanning.
The highest exponent computation also shows that \(F_aP_0\) is spanned
by precisely the basis vectors with \(\ell+|\mu|\le a\).

Define \(W^\beta P_0\) to be spanned by the basis vectors with
\(\rho_L(\nu)-\ell\ge\beta\). Each \(\partial_{y_i}\) preserves that
subspace. The spanning induction gives the additional inclusion
\[
 y^\kappa\tau_2^\ell\delta_{h_L}
      \in W^{\rho_L(\kappa)-\ell}P_0.
\]
In the induction step, the monomial in the first term has weight
\(\rho_L(\sigma-\mathbf e_i)-(\ell-1)=\rho_L(\kappa)-\ell\)
when it occurs. The monomial inside the derivative has weight
\(\rho_L(\sigma)-(\ell-1)=\rho_L(\kappa)-\ell+1/L\).
It follows that multiplication by \(y_i\) preserves \(W^\beta P_0\).
Indeed, commuting \(y_i\) past \(\partial_y^\mu\) gives the term
\(\partial_y^\mu(y^{\nu+\mathbf e_i}\tau_2^\ell\delta_{h_L})\),
whose weight is at least \(\rho_L(\nu)-\ell+1/L\), and a scalar
multiple of \(e_{\nu,\mu-\mathbf e_i,\ell}\) when \(\mu_i>0\).

We verify the characterization of the microlocal \(V\)-filtration
in \cite[\S\,1.1]{MSS}. The filtration \(W\) is exhaustive, discrete
and left-continuous by its basis description. Its \(\beta\)-piece is
generated over the ring of polynomial differential operators with
\(\tau_2^{-1}\) adjoined by the finitely many vectors
\(y^\nu\tau_2^{\lfloor\rho_L(\nu)-\beta\rfloor}\delta_{h_L}\)
with \(0\le\nu_i\le L-2\). Multiplication by \(\tau_2\) shifts the
index by \(-1\) bijectively. Finally, on the vector
\(u=y^\nu\tau_2^\ell\delta_{h_L}\), the graph-action formulas give
\[
 (\tau_2t_2-(\rho_L(\nu)-\ell))u
     =-\frac{1}{L}\sum_{i=1}^q\partial_{y_i}(y_i u).
\]
The terms on the right lie in \(W^{\rho_L(\nu)-\ell+1/L}P_0\).
Since \(\tau_2t_2\) commutes with \(\partial_y^\mu\), this proves that
\(\tau_2t_2-\beta\) acts by zero on the \(\beta\)-graded piece of \(W\).
It also gives \(t_2W^\beta P_0\subseteq W^{\beta+1}P_0\), by applying
\(\tau_2^{-1}\) to \(\tau_2 t_2 W^\beta P_0\).

Localizing at the origin preserves these conditions. In particular,
the localized \(W\)-pieces are stable under the localized differential
operators by the Leibniz rule, and \(\tau_2t_2\) commutes with the
coefficient functions. By the uniqueness in \cite[\S\,1.1]{MSS},
the localized filtration is \(V\) on \(P\). Localization preserves
the intersection of the two filtrations by exactness. Before localizing,
the joint piece has basis given by the two bounds
\(\ell+|\mu|\le a\) and \(\rho_L(\nu)-\ell\ge\beta\). Their images
generate the localized joint piece and lie on the right side of
\eqref{eq:weighted-gen}. For the reverse inclusion,
the monomial inclusion proved above puts
\(\mathcal O_y^{\ge\beta+\ell}\tau_2^\ell\delta_{h_L}\) in \(V^\beta P\).
The differential operators in the \(y\)-variables preserve \(V^\beta P\)
and raise the largest \(\tau_2\)-exponent by at most their order.
This gives both required bounds and proves \eqref{eq:weighted-gen}.

We apply \eqref{eq:joint-lift} at \(\lambda=1\) and expand its second factor
by \eqref{eq:weighted-gen}. For fixed \(\ell\le a\), write a differential
operator of order at most \(a-\ell\) as
\(\sum_{|\kappa|\le a-\ell}d_\kappa(y)\partial_y^\kappa\),
with \(d_\kappa\in\mathcal O_y\). An element of
\(\mathcal O_y^{\ge\beta+\ell}\) is a finite sum of terms \(b_\nu(y)y^\nu\)
with \(\rho_L(\nu)\ge\beta+\ell\). For each such term, the graph
module Leibniz rule gives
\[
 \partial_y^\kappa(b_\nu(y)y^\nu\tau_2^\ell\delta_{h_L})
 =
 \sum_{\mu\le\kappa}
 \binom{\kappa}{\mu}
 (\partial_y^{\kappa-\mu}b_\nu(y))\,
 \partial_y^\mu(y^\nu\tau_2^\ell\delta_{h_L}).
\]
The relation \(\mu\le\kappa\) is taken coordinatewise and
\(\binom{\kappa}{\mu}=\prod_i\binom{\kappa_i}{\mu_i}\).
Thus
\(|\mu|\le|\kappa|\le a-\ell\), while the monomial \(y^\nu\) retains
its original weight condition. Absorbing the derivatives of \(b_\nu\)
and the coefficients \(d_\kappa\) into the coefficients
gives a finite expansion for any \(v\in F_aV^\beta P\):
\begin{equation}\label{eq:weighted-expansion}
 v=\sum_{\mu,\nu,\ell}B_{\mu,\nu,\ell}(y)\,
       \partial_y^\mu(y^\nu\tau_2^\ell\delta_{h_L}),
 \qquad B_{\mu,\nu,\ell}\in\mathcal O_y,
\end{equation}
where the terms satisfy
\[
 \ell\le a,\qquad |\mu|\le a-\ell,\qquad
 \frac{|\nu|+q}{L}\ge\beta+\ell.
\]
At the product stalk, the external product of two submodules is generated
over \(S\) by their pure external products. The preceding expansion can
therefore be inserted in each pure external product in
\eqref{eq:joint-lift}. Since \(\eta\) is \(S\)-linear, the coefficients
\(B_{\mu,\nu,\ell}(y)\) combine with those product coefficients.
Consequently every element of \(F_kV^1\widetilde{\mathcal B}_{\Phi_L}\)
is a finite sum of terms
\begin{equation}
\label{eq:generator}
 T=A_0(x,y)\,\eta\bigl(u\boxtimes
               \partial_y^\mu(y^\nu\tau_2^\ell\delta_{h_L})\bigr),
 \qquad A_0(x,y)\in S,\quad u\in F_pV^\alpha M,
\end{equation}
where, on putting \(d=|\mu|\), their indices satisfy
\begin{equation}
\label{eq:budgets}
 p+\ell+d\le k,
 \qquad
 \alpha-\ell+\frac{|\nu|+q}{L}\ge1.
\end{equation}
Indeed, the order restriction on the factor for \(h_L\) gives \(\ell+d\le a\),
so \(p+\ell+d\le p+a\le k\). Its weight condition gives
\(\rho_L(\nu)-\ell\ge\beta\), so
\(\alpha-\ell+\rho_L(\nu)\ge\alpha+\beta\ge1\).

\section{Simultaneous truncation and the coefficient estimate}\label{sec:truncation}

The terms in \eqref{eq:generator} can contain negative powers of the graph
derivative. The coefficient formula \eqref{eq:theta-quotient} uses the usual
graph module, so we combine reduction modulo \(\mathfrak n_y^r\) with projection to
nonnegative powers.

Fix integers \(k\ge0\) and \(r\ge1\), and use the rings \(R,S\)
and the truncated polynomial ring \(J_r\) from \cref{sec:auxiliary-sum}. A bar on a
coefficient in \(S\) denotes reduction modulo \(\mathfrak n_y^r\), viewed
in \(R\otimes_{\mathbb C}J_r\) via \eqref{eq:taylor-quotient}. This ring
acts on \(\mathcal B_f\otimes_{\mathbb C}J_r\) by
\((a\otimes c)(v\otimes e)=av\otimes ce\), for \(a\in R\),
\(v\in\mathcal B_f\), and \(c,e\in J_r\). The variables \(\tau_1,\tau_2\) distinguish the
two factors before applying \(\eta\). In single graph modules we use \(\tau\)
for the graph differential operator, including \(\tau=\tau_1\) in the
factor for \(f\). Define the coefficient map
\begin{equation}\label{eq:pi}
 \pi_{r,+}:\widetilde{\mathcal B}_{\Phi_L}
 \longrightarrow \mathcal B_f\otimes_{\mathbb C}J_r,\qquad
 \sum_{j\in\mathbb Z} a_j(x,y)\tau^j\delta_{\Phi_L}
 \longmapsto
 \sum_{j\ge0}\overline{a_j(x,y)}\tau^j\delta_f .
\end{equation}
Write \(P_+:\widetilde{\mathcal B}_f\to\mathcal B_f\) for the \(R\)-linear
projection given by
\[
 P_+\left(\sum_{j\in\mathbb Z} b_j(x)\tau^j\delta_f\right)
     =\sum_{j\ge0} b_j(x)\tau^j\delta_f.
\]
The inclusion \(R\hookrightarrow S\) of coefficients independent of \(y\)
also gives the \(R\)-linear map
\[
 \iota_{f,\Phi_L}:\widetilde{\mathcal B}_f\longrightarrow
       \widetilde{\mathcal B}_{\Phi_L},\qquad
 \sum_{j\in\mathbb Z} b_j(x)\tau^j\delta_f
   \longmapsto \sum_{j\in\mathbb Z} b_j(x)\tau^j\delta_{\Phi_L}.
\]
These are maps of the underlying coefficient modules. In particular,
\(\pi_{r,+}\) is linear over \(S\) when the target is given the action
through \(S\to R\otimes_{\mathbb C}J_r\).

\subsection{The exact identity}

In a term of \eqref{eq:generator}, a \(y\)-derivative can act on the
coefficient or on the graph generator. The latter action contributes a
factor of \(y\)-degree \(L-1\) and raises the power of the graph derivative
by one. The two cutoffs in \eqref{eq:pi} constrain which of these
contributions can survive.

\begin{lemma}\label{lem:exact-truncation}
Let $T$ be a term of the form \eqref{eq:generator}, with $d=|\mu|$, $u\in F_p\widetilde{\mathcal B}_f$, and $p+\ell+d\le k$. If $L>k+r$, then
\begin{equation}\label{eq:exact-truncation}
 \pi_{r,+}(T)=
 \overline{A_0(x,y)\,\partial_y^\mu(y^\nu)}\,P_+(\tau^\ell u).
\end{equation}
\end{lemma}

\begin{proof}
In the partially microlocalized graph module of
\(h_L(y)=\sum_{i=1}^q y_i^L\), the action of \(\partial_{y_i}\) on a
term with \(a\in\mathcal O_y\) and \(j\in\mathbb Z\) is
\begin{equation}\label{eq:derivative-hL}
 \partial_{y_i}(a\tau_2^j\delta_{h_L})
   =(\partial_{y_i}a)\tau_2^j\delta_{h_L}
      -Ly_i^{L-1}a\tau_2^{j+1}\delta_{h_L}.
\end{equation}
Choose indices \(i_1,\ldots,i_d\) so that \(i\) occurs \(\mu_i\) times.
For \(0\le e\le d\), let \(C_s^{(e)}\in\mathbb C[y_1,\ldots,y_q]\) be the
coefficient of \(\tau_2^{\ell+s}\delta_{h_L}\) after applying
\(\partial_{y_{i_e}}\cdots\partial_{y_{i_1}}\) to
\(y^\nu\tau_2^\ell\delta_{h_L}\), with the identity operator when \(e=0\).
Thus \(C_0^{(0)}=y^\nu\). Set \(C_s^{(e)}=0\) for \(s<0\) or \(s>e\). Formula
\eqref{eq:derivative-hL} gives the recursion
\[
 C_s^{(e+1)}
   =\partial_{y_{i_{e+1}}}C_s^{(e)}
    -L y_{i_{e+1}}^{L-1}C_{s-1}^{(e)}
 \qquad (0\le e<d).
\]
The two terms come from keeping the current exponent and increasing it
by one, respectively. In particular \(s\) counts the number of times
a derivative has acted on the graph generator. With \(C_s=C_s^{(d)}\),
we obtain
\begin{equation}\label{eq:expansion-C}
 \partial_y^\mu(y^\nu\tau_2^\ell\delta_{h_L})
   =\sum_{s=0}^{d} C_s(y)\tau_2^{\ell+s}\delta_{h_L},
 \qquad C_0(y)=\partial_y^\mu(y^\nu).
\end{equation}
To see the degree explicitly, suppose each nonzero \(C_j^{(e)}\) is
homogeneous of degree \(|\nu|+Lj-e\). The first contribution to
\(C_s^{(e+1)}\), if nonzero, has degree \(|\nu|+Ls-e-1\). The second
has the same degree, since it starts in degree \(|\nu|+L(s-1)-e\)
and is multiplied by a monomial of degree \(L-1\). The claim follows
by induction from \(C_0^{(0)}=y^\nu\). In particular every nonzero
\(C_s\) is homogeneous of ordinary total degree
\[
 \deg C_s=|\nu|-(d-s)+s(L-1)=|\nu|+Ls-d.
\]
Expand the Laurent vector \(u=\sum_{j\le p}u_j(x)\tau^j\delta_f\), with
finitely many nonzero \(u_j\). The map \(\eta\) adds the exponents in the
two factors by \eqref{eq:ts-eta}. For the term indexed by \(s\), this gives
\[
 \begin{aligned}
 \eta\bigl(u\boxtimes C_s(y)\tau_2^{\ell+s}\delta_{h_L}\bigr)
   &=\sum_{j\le p}u_j(x)C_s(y)\tau^{j+\ell+s}\delta_{\Phi_L}\\
   &=C_s(y)\,\iota_{f,\Phi_L}(\tau^{\ell+s}u).
 \end{aligned}
\]
Under \(\pi_{r,+}\), the terms with \(j+\ell+s<0\) are discarded, and each
remaining coefficient \(A_0(x,y)u_j(x)C_s(y)\) reduces to
\(u_j(x)\overline{A_0(x,y)C_s(y)}\) because \(u_j(x)\) involves no
\(y\)-variables. Consequently,
\[
 \begin{aligned}
 T&=A_0(x,y)\sum_{s=0}^d C_s(y)\,\iota_{f,\Phi_L}(\tau^{\ell+s}u),\\
 \pi_{r,+}(T)&=\sum_{s=0}^d
    \overline{A_0(x,y) C_s(y)}\,P_+(\tau^{\ell+s}u).
 \end{aligned}
\]
Suppose \(s\ge1\) and the \(s\)-th summand in the projected expression is
nonzero. Both factors of that summand must be nonzero.
The exponents in \(\tau^{\ell+s}u\) are bounded above by \(p+\ell+s\).
Since \(P_+(\tau^{\ell+s}u)\ne0\), at least one of these exponents is
nonnegative. Thus \(p+\ell+s\ge0\), and the order bound
\(p+\ell+d\le k\) gives
\[
 d-s\le k-(p+\ell+s)\le k .
\]
Put \(b_s=\deg C_s=|\nu|+Ls-d\). Since \(C_s\) is homogeneous,
\(A_0 C_s\in\mathfrak n_y^{b_s}\). Its class modulo \(\mathfrak n_y^r\)
is nonzero, so \(b_s\le r-1\). Rearranging the formula for \(b_s\)
and then using \(d-s\le k\) gives
\[
 (L-1)s=b_s+(d-s)-|\nu|\le r-1+k.
\]
As \(s\ge1\), we get \(L-1\le (L-1)s\le r-1+k\), contrary to
\(L>k+r\). Every term with \(s\ge1\) vanishes after simultaneous
truncation. The remaining \(s=0\) term is
\(\overline{A_0 C_0}\,P_+(\tau^\ell u)\), which is
\eqref{eq:exact-truncation}.
\end{proof}

\begin{remark}
The integers $p$ and $\ell$ may be negative in \eqref{eq:generator}. The bound before discarding the $s\ge1$ terms is $d-s\le k$, obtained from the final nonnegative $\tau$ exponent. Once only $s=0$ remains, the same argument gives $d\le k$ for every surviving term. The identity \eqref{eq:exact-truncation} requires only the order bound. Its right side is a scalar times one complete vector, so the $V$-condition can be checked on the vector as a whole.
\end{remark}

\subsection{Projection to the usual graph module}

In \eqref{eq:exact-truncation}, the surviving term is a truncated scalar
times the vector \(P_+(\tau^\ell u)\). Controlling this vector requires
comparing the joint order and \(V\)-filtration before and after projection
to the usual graph module.

\begin{lemma}\label{lem:projection}
For every $m\in\mathbb Z$ and every $\lambda\in\mathbb Q$ with $\lambda<1$,
\[
 P_+(F_mV^\lambda\widetilde{\mathcal B}_f)
 \subseteq F_mV^\lambda\mathcal B_f .
\]
\end{lemma}

\begin{proof}
If \(m<0\), every power in \(F_m\widetilde{\mathcal B}_f\) is negative,
so the projection is zero. For \(m\ge0\), take
\(v=\sum_{j\le m}b_j(x)\tau^j\delta_f\) in
\(F_mV^\lambda\widetilde{\mathcal B}_f\). Its two parts are
\[
 v_+=\sum_{0\le j\le m}b_j(x)\tau^j\delta_f,\qquad
 v_-=\sum_{j<0}b_j(x)\tau^j\delta_f .
\]
The decomposition is over \(R\) and \(P_+v=v_+\).
The exponent bound gives \(v_-\in F_{-1}\widetilde{\mathcal B}_f\).
By \eqref{eq:negative-F} and the fact that \(V\) is decreasing,
\[
 v_-\in F_{-1}\widetilde{\mathcal B}_f\subseteq F_m\widetilde{\mathcal B}_f,
 \qquad v_-\in V^1\widetilde{\mathcal B}_f\subseteq V^\lambda\widetilde{\mathcal B}_f.
\]
Thus \(v\) and \(v_-\) lie in the same joint filtration piece. Their
difference \(v_+\) still lies in that piece and belongs to
\(\mathcal B_f\) because its exponents are nonnegative. The induced
filtration equality \eqref{eq:strict-micro} then gives
\[
 v_+\in \mathcal B_f\cap F_mV^\lambda\widetilde{\mathcal B}_f
        =F_mV^\lambda\mathcal B_f ,
\]
which is the claimed inclusion.
\end{proof}

\subsection{The quantitative bound}

By \eqref{eq:exact-truncation} and \cref{lem:projection}, we can bound the
projected coefficient vectors by estimating the \(V\)-indices of the
shifted vectors \(\tau^\ell u\) in the surviving terms. The order bound
and the \(y\)-degree cutoff give a common filtration piece for their sum.

\begin{proposition}\label{prop:coefficient-bound}
Suppose $L>k+r$, and set
\[
 \gamma_L=1-\frac{k+r+q-1}{L}.
\]
Then
\begin{equation}\label{eq:coefficient-bound}
 \pi_{r,+}\bigl(F_kV^1\widetilde{\mathcal B}_{\Phi_L}\bigr)
 \subseteq F_kV^{\gamma_L}\mathcal B_f\otimes_{\mathbb C}J_r.
\end{equation}
\end{proposition}

\begin{proof}
Fix \(w\in F_kV^1\widetilde{\mathcal B}_{\Phi_L}\). The lift and
generation formulas \eqref{eq:joint-lift} and \eqref{eq:weighted-gen}
write \(w\) as a finite sum of terms of the form \eqref{eq:generator}
satisfying \eqref{eq:budgets}. The map \(\pi_{r,+}\) is additive, so it
suffices to place the image of each term in the right-hand side of
\eqref{eq:coefficient-bound}. For a term \(T\) with nonzero image,
\cref{lem:exact-truncation} gives
\[
 \pi_{r,+}(T)=\overline{A_0 C_0}\,P_+(\tau^\ell u),
 \qquad C_0=\partial_y^\mu(y^\nu).
\]
In particular \(P_+(\tau^\ell u)\ne0\) and
\(\overline{A_0 C_0}\ne0\).

Set \(m=p+\ell\). Every exponent in \(\tau^\ell u\) is at most \(m\),
so the nonzero projection forces \(m\ge0\). From \(m+d\le k\) we
deduce \(0\le m\le k\) and \(d\le k\). Since \(C_0\ne0\), we have
\(\mu_i\le\nu_i\) for all \(i\), and
\[
 C_0=\left(\prod_{i=1}^{q}\frac{\nu_i!}{(\nu_i-\mu_i)!}\right)y^{\nu-\mu}.
\]
Thus \(A_0 C_0\in\mathfrak n_y^{|\nu|-d}\). As its class modulo
\(\mathfrak n_y^r\) is nonzero, we obtain
\[
 |\nu|-d\le r-1,\qquad |\nu|\le r-1+d\le r-1+k.
\]
The \(V\)-bound in \eqref{eq:budgets} gives the first inequality below.
The bound on \(|\nu|\) gives the second because \(L>0\).
\begin{equation}\label{eq:gamma-bound}
 \alpha-\ell\ \ge\ 1-\frac{|\nu|+q}{L}\ \ge\ \gamma_L.
\end{equation}
The vector \(u\) starts in \(F_pV^\alpha\widetilde{\mathcal B}_f\).
Multiplication by \(\tau^\ell\) changes the order to \(p+\ell=m\)
and the \(V\)-index to \(\alpha-\ell\) by \eqref{eq:micro-shift}.
Since \(V\) is decreasing, \eqref{eq:gamma-bound} gives
\[
 \tau^\ell u\in F_{p+\ell}V^{\alpha-\ell}\widetilde{\mathcal B}_f
             \subseteq F_mV^{\gamma_L}\widetilde{\mathcal B}_f.
\]
Since \(\gamma_L<1\), \cref{lem:projection} gives
\[
 P_+(\tau^\ell u)\in F_mV^{\gamma_L}\mathcal B_f
                       \subseteq F_kV^{\gamma_L}\mathcal B_f.
\]
Expand the truncated coefficient in the monomial basis of \(J_r\) as
\(\overline{A_0 C_0}=\sum_{|\xi|<r}a_\xi(x)\overline{y^\xi}\), where \(\xi\)
runs over multi-indices and \(a_\xi(x)\in R\). The target filtration piece is an \(R\)-submodule,
since both filtrations are stable under multiplication by \(R\).
Consequently
\[
 \overline{A_0 C_0}\,P_+(\tau^\ell u)
   =\sum_{|\xi|<r}\bigl(a_\xi(x)P_+(\tau^\ell u)\bigr)
                      \otimes\overline{y^\xi}
   \in F_kV^{\gamma_L}\mathcal B_f\otimes_{\mathbb C}J_r .
\]
This verifies the inclusion for each nonzero image. The remaining
terms have zero image, and summing proves \eqref{eq:coefficient-bound}.
\end{proof}

\subsection{Proof of the estimate in the added variables}

The coefficient formula \eqref{eq:theta-quotient} requires the truncated
vector to lie in the \(V^1\)-piece. The hypothesis on \(L\) in
\cref{lem:added-variables-estimate} lets the gap \eqref{eq:gap} turn the
\(V^{\gamma_L}\)-bound in \cref{prop:coefficient-bound} into this membership.

\begin{proof}[Proof of \cref{lem:added-variables-estimate}]
The inequality \((k+r+q-1)/L<\varepsilon_f\) gives
\(1-\varepsilon_f<\gamma_L<1\). The decreasing filtration satisfies
\[
 V^1\mathcal B_f\subseteq V^{\gamma_L}\mathcal B_f
   \subseteq V^{1-\varepsilon_f}\mathcal B_f=V^1\mathcal B_f
\]
by \eqref{eq:gap}. In particular, the intersection with \(F_k\mathcal B_f\)
is the same at \(\gamma_L\) and \(1\). Thus \eqref{eq:coefficient-bound} gives
\begin{equation}\label{eq:tuple-V1}
 \pi_{r,+}(F_kV^1\widetilde{\mathcal B}_{\Phi_L})
 \subseteq F_kV^1\mathcal B_f\otimes_{\mathbb C}J_r .
\end{equation}
For \(b\in I_k(\Phi_L)\), choose the vector \(w\) of
\eqref{eq:auxiliary-representative}. Since the usual graph module embeds
in its microlocalization compatibly with both filtrations, we have
\[
 w\in F_kV^1\mathcal B_{\Phi_L}
     \subseteq F_kV^1\widetilde{\mathcal B}_{\Phi_L}.
\]
The vector \(w\) has only nonnegative powers of \(\tau\). Therefore
\[
 \pi_{r,+}(w)=\sum_{j=0}^k \overline{v_j(x,y)}\,\tau^j\delta_f
      =\overline w
      \in F_kV^1\mathcal B_f\otimes_{\mathbb C}J_r
\]
by \eqref{eq:tuple-V1}. Use the coefficient vectors \(w_\nu\) of
\cref{sec:auxiliary-sum}, so that
\(\overline w=\sum_{|\nu|<r}w_\nu\otimes\overline{y^\nu}\).
For each \(\nu\) with \(|\nu|<r\), let \(\lambda_\nu:J_r\to\mathbb C\)
extract the coefficient of \(\overline{y^\nu}\) in the monomial basis.
Applying \(\operatorname{id}_{\mathcal B_f}\otimes\lambda_\nu\) to the
inclusion above gives
\[
 w_\nu\in F_kV^1\mathcal B_f \qquad (|\nu|<r).
\]
Equation \eqref{eq:theta-quotient} now identifies the coefficient of
\(\overline{y^\nu}\) in \(\overline b\) with \(\Theta_{f,k}(w_\nu)\),
which lies in \(I_k(f)\) by \eqref{eq:theta}. In particular,
\[
 \overline b=(\Theta_{f,k}\otimes\operatorname{id}_{J_r})(\pi_{r,+}(w))
   \in I_k(f)\otimes_{\mathbb C}J_r
   \simeq\frac{I_k(f)S+\mathfrak n_y^r}{\mathfrak n_y^r}.
\]
To lift this back to \(S\), the polynomial
\(\sum_{|\nu|<r}\Theta_{f,k}(w_\nu)y^\nu\) belongs to \(I_k(f)S\)
and has reduction \(\overline b\). Its difference from \(b\) lies
in \(\mathfrak n_y^r\). Hence \(b\in I_k(f)S+\mathfrak n_y^r\) for
every \(b\in I_k(\Phi_L)\), proving \eqref{eq:added-variables-estimate}.
\end{proof}

\section{Proof of the approximation theorem}\label{sec:proof-main}

We use \eqref{eq:added-variables-estimate} to bound the Hodge ideals of
members of an auxiliary ideal, then combine the bounds using
\cite[Definition~2.1 and Theorem~2.5]{MPI}.

\begin{proof}[Proof of the \mainthmref]
Fix \(X,D,x,k,r\) as in \cref{conj:approximation} and put \(n=\dim X\).
The ideal sheaf \(\mathfrak m_x\) is the unit ideal away from \(x\), so
both inclusions in \eqref{eq:intro-conjecture} are determined by their stalks
at \(x\). Use \(R=\mathcal O_{X,x}\) and
\(\mathfrak m=(\mathfrak m_x)_x\) as above. If \(x\notin D\), then
\(I_k(D)_x=R\). The same holds for \(n\leq1\), since a
nonempty reduced divisor germ on a smooth curve is smooth. In these
cases \(N=1\) suffices.

Suppose \(x\in D\) and \(n\geq2\), and choose a local equation \(f\) of
\(D\) at \(x\). For a local equation \(h\), write \((h)=hR\).
We use \(I_k(h)\) for the algebraic stalk defined in
\eqref{eq:local-hodge-notation}. For a local equation \(g\) of \(D'\),
the hypothesis in \eqref{eq:intro-conjecture} becomes
\((g)\subseteq(f)+\mathfrak m^N\), or \(g\in(f)+\mathfrak m^N\).
Thus it suffices to find \(N\) independent of \(g\) such that
\(I_k(g)\subseteq I_k(f)+\mathfrak m^r\) for every such reduced germ.

Take \(\varepsilon_f\) as in \eqref{eq:gap} and choose a positive integer
\(L\) such that
\begin{equation}\label{eq:choice-L}
 \frac{k+r+n-1}{L}<\varepsilon_f.
\end{equation}
We may take \(L=\lfloor (k+r+n-1)/\varepsilon_f\rfloor+1\).
As \(\varepsilon_f<1\), this gives
\(L>k+r+n-1>k+r\). With \(q=n\), this verifies both hypotheses on \(L\)
in \cref{lem:added-variables-estimate}. Choose a regular system of parameters
\(x_1,\ldots,x_n\) in \(R\), so that their classes form
a basis of \(\mathfrak m/\mathfrak m^2\) and they generate \(\mathfrak m\).
Represent these germs and \(f\) by regular functions on a common affine
neighborhood \(U\) of \(x\), using the same symbols for the representatives.
The nilradical of \(\mathcal O_U/(f)\), the sheaf of nilpotent elements,
is coherent with zero stalk at \(x\), since
\(R/(f)\) is reduced. After removing its support the
divisor of \(f\) is reduced. The ideal sheaf generated by the \(x_i\)
is contained in the ideal sheaf \(\mathfrak m_x|_U\) of the point \(x\).
Their stalks at \(x\) are both \(\mathfrak m\), so the quotient of
the latter by the former has zero stalk there. Removing its support
and shrinking to an affine neighborhood makes the two ideal sheaves
equal on \(U\). Hence the zero scheme of the \(x_i\), with structure
sheaf \(\mathcal O_U/(x_1,\ldots,x_n)\), is the reduced point \(x\).
Use \(A=\Gamma(U,\mathcal O_U)\) for the ring of regular functions on
this affine \(U\). The functions \(f,x_1^L,\ldots,x_n^L\) generate the
ideal sheaf
\[
 \mathfrak a_L=(f,x_1^L,\ldots,x_n^L)\mathcal O_U.
\]
Its zero scheme \(V(\mathfrak a_L)\) is the closed subscheme of \(U\)
with structure sheaf \(\mathcal O_U/\mathfrak a_L\). The common zero
set of the generators is still \(\{x\}\), since taking powers preserves
the zero sets of the \(x_i\) and \(f(x)=0\).

For a nonzero coherent ideal sheaf \(\mathfrak a\) on \(U\), its
divisorial part, or fixed divisor, is
\[
 \operatorname{div}(\mathfrak a)=\sum_B m_B B,\qquad
 m_B=\min_{0\ne h\in\mathfrak a_{\eta_B}}\operatorname{ord}_B(h).
\]
Here \(B\) runs over prime divisors, meaning irreducible closed
subvarieties of codimension one, and \(\eta_B\) is its generic point,
corresponding to the prime ideal that defines \(B\) in \(A\).
For nonzero \(h\in\mathcal O_{U,\eta_B}\), its order
\(\operatorname{ord}_B(h)\) is the exponent of the maximal ideal in
the principal ideal \((h)\) of this discrete valuation ring. Thus
\(m_B\) is the minimum vanishing order imposed by \(\mathfrak a\)
along \(B\). It can be positive only on the finitely many divisorial
components of the zero set of \(\mathfrak a\). Because
\(V(\mathfrak a_L)\) is supported at a point of codimension \(n\geq2\),
we have
\(\operatorname{div}(\mathfrak a_L)=0\).

A reduced member of \(\mathfrak a_L\) on \(U\) means a reduced
effective divisor \(D_h=(h=0)\) cut out by a nonzero regular function
\(h\in\Gamma(U,\mathfrak a_L)\). We use the coefficient-one Hodge
ideal \(I_k(\mathfrak a_L):=I_k(\mathfrak a_L^1)\) of Musta\c{t}\u{a}
and Popa \cite[Definition~2.1 and Remark~2.2]{MPI}. In the case of
zero divisorial part it is the sum of ideal sheaves
\[
 I_k(\mathfrak a_L)=\sum_{D_h} I_k(D_h),
\]
where \(D_h\) ranges over these reduced members. The exponent \(1\)
means each divisor enters the sum with coefficient one, so each
summand is the ordinary Hodge ideal of the divisor. A reduced member
germ at \(x\) is cut out by an element \(g\in(\mathfrak a_L)_x\)
defining a reduced divisor germ at \(x\). The corresponding stalk
formula is
\begin{equation}\label{eq:all-members-sum}
 I_k(\mathfrak a_L)_x
 =
 \sum_{\substack{g\in(\mathfrak a_L)_x\\
                  g\text{ defines a reduced divisor germ}}} I_k(g).
\end{equation}
Indeed, taking a stalk commutes with sums of ideal sheaves. Each
divisor contributing to the defining sum on \(U\) gives a term on the
right of \eqref{eq:all-members-sum}. Conversely, for a germ \(g\) on
the right, write \(g=b_0f+\sum_{i=1}^n b_ix_i^L\) with
\(b_i\in R\). On a smaller affine neighborhood of
\(x\) the coefficients \(b_i\) are represented by regular functions,
so this expression realizes \(g\) as a section of the restricted ideal.
Shrink once more so that its divisor is reduced. By compatibility of
the Hodge ideal with restriction to affine open subsets
\cite[Remark~2.7]{MPI}, its contribution at \(x\) lies in the same
stalk \(I_k(\mathfrak a_L)_x\). In particular,
\begin{equation}\label{eq:arbitrary-member}
 I_k(g)\subseteq I_k(\mathfrak a_L)_x
 \qquad\text{for every such }g.
\end{equation}
An element of an ideal sum is, by definition, a finite sum of
elements drawn from the summands. Since \(R\) is
Noetherian, each such ideal sum is already the sum of finitely many
of those ideals. In fact a finite set of generators for the sum
uses only finitely many summands across its finite expressions.

Let \(\mathbb A_{\mathbb C}^{n+1}\) be the affine space of coefficient
tuples with coordinates \(a_0,\ldots,a_n\). We consider divisors with
equations of the form
\[
 a_0f+\sum_{i=1}^n a_i x_i^L,
 \qquad (a_0,\ldots,a_n)\in\mathbb A_{\mathbb C}^{n+1}.
\]
In this family, a general coefficient tuple is taken from a suitable
nonempty Zariski open subset of the parameter space. The linear system is the
family of divisors of nonzero functions in the complex linear span
of \(f,x_1^L,\ldots,x_n^L\). Its base locus, the common zero set of
those generators, is \(\{x\}\). The system is therefore base point
free on \(U\setminus\{x\}\), where Bertini gives smoothness of a
general member. Every irreducible
component of a divisor on \(U\) has codimension one, so the point \(x\)
cannot support a repeated component. Hence the general member is
reduced on \(U\).

The general-member theorem \cite[Theorem~2.5]{MPI} expresses
\(I_k(\mathfrak a_L)\) as the sum over a nonempty Zariski open subset
\(W_0\subseteq\mathbb A_{\mathbb C}^{n+1}\) of such coefficients.
We may pass to any nonempty Zariski open subset
of \(W_0\) by the evaluation argument in \cite[Lemma~2.4]{MPI}.
To see its role, on \(W_0\) the ideals in the sum are generated by
evaluations of a fixed finite list of polynomials in \(A[a_0,\ldots,a_n]\),
as in the proof of
\cite[Theorem~2.5]{MPI}. For each polynomial in the list, its
coefficients span a finite-dimensional complex vector space. Any
linear functional on that space vanishing on the evaluations on a
nonempty Zariski open set gives the zero scalar polynomial. It therefore
vanishes on every coefficient. Thus the evaluations on the smaller
open set still span all the coefficients, giving the same ideal sum.

Take \(W=W_0\cap\{a_0\ne 0\}\), which is nonempty since affine
space is irreducible. Dividing by the nonzero scalar \(a_0\) gives
the normalized coefficient tuple \(\lambda=(\lambda_1,\ldots,\lambda_n)\)
and the corresponding equation
\[
 G_\lambda=f+\sum_{i=1}^n\lambda_i x_i^L,
 \qquad \lambda_i=\frac{a_i}{a_0}.
\]
The coordinates \((a_0,\lambda)\) identify the chart \(a_0\ne0\)
with \(\mathbf G_m\times\mathbb A_{\mathbb C}^n\), where
\(\mathbf G_m=\mathbb A_{\mathbb C}^1\setminus\{0\}\) is the
multiplicative group and the second factor is the affine space of
normalized coefficients. The projection to the second factor is
smooth, hence open. Its image of \(W\) is a nonempty Zariski open
set \(\Lambda\).
Every \(\lambda\in\Lambda\) comes from a member indexed by a point of
\(W\), and multiplying an equation by \(a_0\) leaves the divisor and its
Hodge ideals unchanged. Taking the stalk of the general-member formula
and grouping the same normalized equations gives
\begin{equation}\label{eq:general-members-sum}
 I_k(\mathfrak a_L)_x=\sum_{\lambda\in\Lambda} I_k(G_\lambda).
\end{equation}

To realize \(G_\lambda\) by restriction, take the product
\(Y=U\times\mathbb A_{\mathbb C}^n\). Here the affine factor has
coordinates \(y_1,\ldots,y_n\) and origin \(0\), with every \(y_i=0\).
Pulling \(f\) back from \(U\) gives the regular function
\(\Phi_L=f+\sum_{i=1}^n y_i^L\) on \(Y\). Its divisor is reduced.
At the generic point of a repeated component, differentiating a local
equation of multiplicity at least two would yield zero on that
component, putting it in the common zero set of
\(\partial_{y_1}\Phi_L=L y_1^{L-1}\) and
\(\partial_{y_2}\Phi_L=L y_2^{L-1}\), which has codimension two.

With \(q=n\), the local ring \(S=\mathcal O_{Y,(x,0)}\) and the ideal
\(\mathfrak n_y=(y_1,\ldots,y_n)S\) are those of \cref{sec:auxiliary-sum}.
\Cref{lem:added-variables-estimate} gives
\(I_k(\Phi_L)\subseteq I_k(f)S+\mathfrak n_y^r\) in \(S\).
Here \(I_k(f)S\) is the extension along \(R\to S\) induced by
the projection \(Y\to U\).

Fix \(\lambda\in\Lambda\). Choose \(c_i\in\mathbb C\) such that
\(c_i^L=\lambda_i\) for \(1\leq i\leq n\), which is possible over
\(\mathbb C\). Let \(\Gamma_\lambda\subset Y\) be the graph of the map
from \(U\) to the \(y\)-space given by the functions \(c_ix_i\). Its
equations are \(y_i=c_ix_i\) for \(1\leq i\leq n\), and it is smooth
because its projection to \(U\) is an isomorphism. This projection
identifies its local ring at \((x,0)\) with \(R\).
In the translated coordinates
\(y_i-c_ix_i\), restriction is evaluation at zero. Hence these coordinates
generate the kernel of the evaluation map
\[
 \rho_\lambda:S\longrightarrow R,
 \qquad
 P(y_1,\ldots,y_n)\longmapsto P(c_1x_1,\ldots,c_nx_n)
 \quad\bigl(P\in A[y_1,\ldots,y_n]\bigr).
\]
The substitution on a local fraction applies to both its numerator
and denominator, since the value of the substituted denominator at
\(x\) equals its nonzero value at \((x,0)\). The map is surjective
because it is the identity on functions pulled back from \(U\).
We have \(\rho_\lambda(\Phi_L)=G_\lambda\) by \(c_i^L=\lambda_i\).
The ideal \(I_k(f)S\) is generated by pullbacks from
\(I_k(f)\), and each \(c_ix_i\) belongs to \(\mathfrak m\), giving
\[
 \rho_\lambda\!\left(I_k(f)S\right)=I_k(f),
 \qquad
 \rho_\lambda\!\left(\mathfrak n_y^r\right)
      =(c_1x_1,\ldots,c_nx_n)^r\subseteq\mathfrak m^r .
\]

The restriction of an ideal \(K\subseteq S\) to the graph
is the extended ideal \(K\mathcal O_{\Gamma_\lambda,(x,0)}\), the image
of \(K\otimes_{S}\mathcal O_{\Gamma_\lambda,(x,0)}
\to\mathcal O_{\Gamma_\lambda,(x,0)}\). Under the local ring
identification this ideal equals \(\rho_\lambda(K)\), since
\(\rho_\lambda\) is surjective. The graph is smooth, and its
intersection with the ambient divisor is cut out by the nonzero
function \(G_\lambda\), a local equation of a reduced Cartier divisor.
The restriction theorem
\cite[Theorem~A and Corollary~3.4]{MPR} gives the first inclusion
below, and \eqref{eq:added-variables-estimate} gives the second.
\begin{align}
 I_k(G_\lambda)
 &\subseteq I_k(\Phi_L)\mathcal O_{\Gamma_\lambda,(x,0)}
      =\rho_\lambda\!\left(I_k(\Phi_L)\right)
      \label{eq:algebraic-restrict}\\
 &\subseteq \rho_\lambda\!\left(I_k(f)S+
                    \mathfrak n_y^r\right) \notag\\
 &= I_k(f)+\rho_\lambda\!\left(\mathfrak n_y^r\right)
      \subseteq I_k(f)+\mathfrak m^r .
      \label{eq:general-member-bound}
\end{align}
The bound holds for every \(\lambda\in\Lambda\) with the same \(L\).
Each summand in \eqref{eq:general-members-sum} is therefore contained
in \(I_k(f)+\mathfrak m^r\), and this ideal contains their sum. Hence
\begin{equation}\label{eq:ideal-member-bound}
 I_k(\mathfrak a_L)_x\subseteq I_k(f)+\mathfrak m^r .
\end{equation}

We now choose \(N\) so that \((\mathfrak a_L)_x\) contains
\((f)+\mathfrak m^N\).
Set \(N=n(L-1)+1\). Since the parameters generate \(\mathfrak m\),
the products of \(N\) of them generate \(\mathfrak m^N\).
For \(x_1^{b_1}\cdots x_n^{b_n}\) of total degree \(N\), the inequalities
\(b_i\leq L-1\) for all \(i\) would give \(\sum_i b_i\leq n(L-1)\).
Thus some \(b_i\geq L\), and the monomial lies in \((x_i^L)\).
This gives
\[
 \mathfrak m^N\subseteq (x_1^L,\ldots,x_n^L)R,
 \qquad
 (f)+\mathfrak m^N\subseteq(\mathfrak a_L)_x .
\]
For every \(g\in(f)+\mathfrak m^N\) defining a reduced divisor germ,
\eqref{eq:arbitrary-member} and \eqref{eq:ideal-member-bound} now give
\begin{equation}\label{eq:local-approximation}
 I_k(g)\subseteq I_k(\mathfrak a_L)_x
         \subseteq I_k(f)+\mathfrak m^r.
\end{equation}
The integer \(N=n(L-1)+1\) therefore works uniformly. For the explicit
choice of \(L\) above, \(L-1\le (k+r+n-1)/\varepsilon_f\). Since
\(k+r\ge1\), we have \(k+r+n-1\le n(k+r)\), and hence
\[
 N\le \frac{n(k+r+n-1)}{\varepsilon_f}+1
   \le \left(\frac{n^2}{\varepsilon_f}+1\right)(k+r).
\]
The choice of \(\varepsilon_f\) uses only the graph filtration of \(f\)
at \(x\), so the bound is linear in \(k+r\) for fixed \(X,D,x\).
For any \(D'\)
satisfying the hypothesis in \eqref{eq:intro-conjecture}, the inclusion just
proved is the desired inclusion at \(x\). Together with the automatic
inclusion away from \(x\), this proves the sheaf statement.
\end{proof}

\begingroup
\renewcommand{\bibliofont}{\footnotesize}

\endgroup

\end{document}